\documentclass[11pt,a4paper]{article}
\usepackage[pdftex]{graphicx}
\usepackage{amsmath,amssymb,amsfonts,amsthm}
\numberwithin{equation}{section}
\usepackage{indentfirst}
\usepackage{enumitem} 
\usepackage[margin=1.3in]{geometry}
\usepackage{fancyhdr}
\usepackage{makecell}

\usepackage[colorlinks=true,linkcolor=blue,citecolor=red,urlcolor=cyan]{hyperref}
\usepackage{titlesec}
\usepackage{etoolbox}
\usepackage{graphicx}  
\usepackage{changepage}
\theoremstyle{plain}
\newtheorem{theorem}{Theorem}[section]

\newtheorem{proposition}[theorem]{Proposition}
\newtheorem{definition}[theorem]{Definition}

\makeatletter
\renewcommand{\maketitle}{
	\begin{center}
		{\Large\bfseries{\@title}\par}
		\vskip 1em
		{\normalsize
			\lineskip .5em
			\begin{tabular}[t]{c}
				\@author
			\end{tabular}\par}
		\vskip 1.5em
	\end{center}
}
\makeatother
\renewenvironment{abstract}{
	\begin{adjustwidth}{1.3cm}{1.3cm}
		\noindent{\large\bfseries{A{\scriptsize BSTRACT.}}}
	}{
	\end{adjustwidth}
}

\usepackage{color}
\usepackage{xcolor}
\usepackage[normalem]{ulem} 
\usepackage{soul}

\usepackage{graphicx} 
\usepackage{xstring}  

\usepackage{xstring}
\usepackage{graphicx} 

\usepackage{marvosym}

\begin{document}
	
	\title{Congruences for Cubic Partition Triples}

	\author{M. P. Thejitha and S. N. Fathima}
	
	\maketitle
	\begin{abstract}
	Zhao and Zhong defined the cubic partition pairs as the partition pairs $(\pi_1, \pi_2)$ where $\pi_1$ and $\pi_2$ are cubic partitions such that sum of parts in $\pi_1$ and $\pi_2$ is $n$. We extend the definition of cubic partition pairs to cubic partition triples and denote the number of such partitions by $b_3(n)$. We establish congruences for $b_3(n)$ modulo primes $5$ and $7$. We construct holomorphic modular forms and use Sturm's criterion to prove our congruences.
		\\
		
		
	\end{abstract}
	
	\bigskip
	
	\vspace{0.5em}
		\section{Introduction}
	Let $n$ be a non-negative integer. Throughout this paper, we assume that $a$ and $q$ are complex numbers with $|q|<1$ and adopt the following standard notations.
	\begin{align*}
		(a;q)_0:=1,\;\;(a;q)_n:=\prod_{j=0}^{n-1}(1-aq^j),	\;\; \text{and} \;\;(a;q)_\infty = \prod_{n=0}^\infty(1-aq^{n}).
	\end{align*}
	A partition of a positive integer $n$ is a finite sequence of positive integers $\lambda_1\ge\lambda_2\ge...\ge\lambda_r\ge1$ whose sum equals $n$. Each integer $\lambda
	_i$ is called a part of the partition. The number of partitions of $n$ is denoted by $p(n)$, with convention that $p(0)=1$. The generating function of $p(n)$ is given by
	\begin{align*}
		\sum_{n=0}^{\infty}p(n)q^n=\dfrac{1}{f_1},
	\end{align*}
	where $f_m^k:=(q^m;q^m)_\infty^k$ is used to shorten the notation.
	
	Chan \cite{chan} introduced the cubic partition function which arises from Ramanujan’s cubic continued fraction. The cubic partition of $n$ is a partition where even
	parts may appear in two colors. Subsequently, Zhao and Zhong \cite{zhao} studied the arithmetic properties of the cubic partition pairs $(\pi_1,\pi_2)$ where $\pi_1$ and $\pi_2$ are cubic partitions such that the sum of parts in $\pi_1$ and $\pi_2$ equals to $n$. We denote the number of such partitions by $b(n)$. For example, $b(2)=7$, since the cubic partition pairs of $2$ are
	\begin{align*}
		(2_1,\phi),\; (\phi,2_1),\; (2_2,\phi),\; (\phi,2_2),\; ((1,1),\phi),\; (\phi,(1,1)),\; (1,1).
	\end{align*} 
	The generating function for $b(n)$ is given by
	\begin{align*}
		\sum_{n=0}^{\infty}b(n)q^n=\dfrac{1}{f_1^2f_2^2}.
	\end{align*}
	Zhao and Zhong \cite{zhao} established the following Ramanujan-type congruences 5,7 and 9 for $b(n)$. For all $n\ge 0$, 
	\begin{align*}
		b(5n+4)&\equiv0\pmod{5}\\
		b(7n+i)&\equiv 0\pmod{7}\\
		b(9n+7)&\equiv 0\pmod{9},
	\end{align*}
	where $i=2,3,4,6$. Furthermore, Kim \cite{kim} introduced two 
	partition statistics to give combinatorial explanations of Zhao and Zhong's congruences modulo $5$ and $7$. Lin \cite{lin} proved congruences for $b(n)$ modulo $27$,
	\begin{align*}
		b(27n+16)\equiv b(27n+25)\equiv b(81n+61)\equiv 0 \pmod{27},
	\end{align*}
	together with several infinite families. He also conjectured congruences modulo $49$, $81$ and $243$, 
	which motivated much of the work that followed. Over the last several years including Chern \cite{chern}, Gireesh and Naika \cite{mnaika}, Hirschhorn \cite{hir} and Lin et al.\ \cite{lin1} worked on these conjectures modulo $81$ and $243$ and established congruences modulo higher powers of $3$. The conjecture modulo $49$
	was confirmed by Ray and Barman \cite{chir} using the theory of modular forms. The above works suggest that cubic partition pairs are far from a routine extension of cubic 
	partitions. 
	
	As a natural extension we study the cubic partition triples $(\pi_1, \pi_2, \pi_3)$ which is a partition triple wherein $\pi_1$, $\pi_2$, and $\pi_3$ are cubic partitions such that sum of parts in $\pi_1$, $\pi_2$ and $\pi_3$ is $n$. We let $b_3(n)$ denote the number of such partitions and
	the generating function for $b_3(n)$ is given by
	\begin{align*}
		\sum_{n=0}^{\infty}b_3(n)q^n=\dfrac{1}{f_1^3f_2^3}.
	\end{align*}
	Chern and Wang \cite{chern2} studied the number of $2$-color partition triples of $n$ where one of the colors appear only in parts that are multiples of $3$. One can readily see that partition function $b_3(n)$ can be viewed as the number of $2$ color partition triples of $n$ where one of the colors appear only in the parts that are multiples of $2$.
	
	The purpose of this paper is to study the arithmetic properties of the partition function $b_3(n)$ modulo $5$ and $7$. Our proofs rely entirely on modular forms avoiding the use of elementary generating function manipulations. These results are summarized in the following theorems.
	\begin{theorem}\label{7kt1}
		For $n\ge 0$, we have
		\begin{align*}
			b_3(45n+21)\equiv b_3(45n+36)\equiv 0\pmod{5}.
		\end{align*}
	\end{theorem}
	\begin{theorem}\label{7kt2}
		For $n\ge 0$, we have
		\begin{align}
			b_3(55n+21)&\equiv 0\pmod{5} \text{\quad if \quad} n\not\equiv 1\pmod{11} \label{7ke1}\\
			b_3(35n+31)&\equiv 0\pmod{7}\text{\quad if \quad} n\not\equiv 1\pmod{5}. \label{7ke2}
		\end{align}
	\end{theorem}
	\begin{theorem}\label{7kt4}
		For $n\ge 0$, we have
		\begin{align*}
			b_3(49n+31)\equiv 0\pmod{7}.
		\end{align*}
	\end{theorem}
	
	\begin{theorem}\label{7kt3}
		For $n\ge 0$, we have
		\begin{align*}
			b_3(63n+30)\equiv b_3(63n+48)\equiv b_3(63n+57)\equiv 0 \pmod{7}.
		\end{align*}
	\end{theorem}
	\section{Preliminaries}\label{7ks2}
	Let $\mathbb{H}$ denote the complex upper-half plane. For a positive integer $k$, the complex vector space of modular forms of weight $k$ with respect to congruence subgroup $\Gamma$ is denoted by $M_k(\Gamma)$. For more on the theory of modular forms, see \cite{wom}.
	\begin{definition}[{{\cite[Definition~1.15]{wom}}}]
		Let $\chi$ be a Dirichlet character modulo $N$. Then a modular form $f\in M_k(\Gamma_1(N))$ has Nebentypus character $\chi$ if
		\begin{align*}
			f\left(\dfrac{az+b}{cz+d}\right)=\chi(d)(cz+d)^kf(z),
		\end{align*} 
		for all $z\in \mathbb{H}$ and all $\begin{bmatrix}
			a & b \\
			c & d
		\end{bmatrix}\in\Gamma_0(N)$. We denote the space of such modular forms by $M_k(\Gamma_0(N),\chi)$. If $\chi$ is the trivial character, then we denote $M_k(\Gamma_0(N),\chi)$ by $M_k(\Gamma_0(N))$.
	\end{definition}
	
	\indent We recall that Dedekind's eta-function $\eta(z)$ is defined by
	\begin{align}\label{2.1}
		\eta(z):=q^{1/24}\prod_{n=1}^\infty(1-q^{n}), 
	\end{align}
	where $q=e^{2\pi iz}$. A function is called an eta-quotient if it is of the form
	\begin{align}\label{7k2.2}
		f(z)=\prod_{\delta\mid N}\eta(\delta z)^{r_\delta},
	\end{align}
	where $N$ is a positive integer and $r_{\delta}$ is an integer.
	
	The proofs of the above-mentioned main theorems require a few well known results from the theory of modular forms.
	\begin{theorem}[{{\cite[Theorem~1.64 and 1.65]{wom}}}]\label{t2.1}
		If $ f(z)= \prod_{\delta \mid N} \eta(\delta z)^{r_\delta}$ is an eta-quotient with
		$k= \frac{1}{2} \sum_{\delta \mid N}{r_\delta} \in \mathbb{Z}$, and satisfies the following criteria:
		\begin{align}\label{2.3}
			\sum_{\delta\mid N} \delta {r_\delta} \equiv 0 \pmod {24},
		\end{align}
		\begin{align}\label{2.4}
			\sum_{\delta \mid N} \frac{N}{\delta}  {r_\delta} \equiv 0 \pmod {24},
		\end{align}
		then $f(z)$ satisfies 
		\begin{align*}
			f\left(\dfrac{az+b}{cz+d}\right)=\chi(d)(cz+d)^kf(z)
		\end{align*} 
		for every $\begin{bmatrix}
			a & b \\
			c & d
		\end{bmatrix}\in \Gamma_0(N)$, where the character $\chi$
		is defined by
		$\chi (d) := \bigg( \frac{(-1)^k \prod_{\delta \mid N} \delta^{r_\delta}}{d} \bigg)$. In addition, if $c,d,$ and $N$ are positive integers with $d\mid N$ and $gcd(c,d)=1$, then the order of vanishing of $f(z)$ at the cusp $\frac{c}{d}$ is 
		\begin{align*}
			\dfrac{N}{24}\sum_{\delta\mid N} \frac{gcd(d,\delta)^2 r_\delta}{ gcd(d,\frac{N}{d})d\delta}.		
		\end{align*}
	\end{theorem}
	If $f(z)$ is an eta-quotient associated with positive integer weight $k$ satisfying the conditions of the above theorem and is holomorphic at all the cusps of $\Gamma_0(N)$, then $f(z) \in M_k(\Gamma_0(N), \chi )$.
	
	Let $m$ be a positive integer and $f(z)=\sum_{n=0}^{\infty}a(n)q^n$ with integer coefficients. The $ord_m
	(f(z))$ is defined by  $ord_m
	(f(z))=inf\{n\mid c(n)\not \equiv0 \pmod m\}$. Sturm \cite{sturm} proved the following theorem to determine whether two modular forms are congruent modulo a prime.
	\begin{theorem}[{{\cite[Theorem~2.58]{wom}}}]\label{sturm}
		Suppose p be a prime and $f(z)=\sum_{n=0}^{\infty}a(n)q^n$ and $g(z)=\sum_{n=0}^{\infty}b(n)q^n$ such that $f(z)$, $g(z) \in M_k(\Gamma_0(N), \chi)\cap \mathbb{Z}[[q]]$. If 
		\begin{align*}
			ord_p(f(z)-g(z))>\frac{kN}{12}\prod_{t\;prime, \;t\mid N}\bigg(\frac{1+t}{t}\bigg),
		\end{align*}
		then $ord_p(f(z)-g(z))=\infty$, $($which implies $a(n)\equiv b(n)\pmod p$$)$. 
	\end{theorem}
	We also need the following result due to Lovejoy \cite{lov}.
	\begin{proposition}\label{7kplov}
		Suppose that $f=\sum_{n=0}^{\infty}a(n)q^n$, $g=\sum_{n=0}^{\infty}b(mn)q^{mn}$ with $b(0)=1$, and
		\begin{align*}
			fg=\sum_{n=0}^{\infty}c(n)q^n.	
		\end{align*} 
		Let $t$ be a residue class modulo $m$. Then,
		\begin{enumerate}
			\item If $a(mn+t)\equiv 0\pmod{M}$ for $0\le n\le N$, then $c(mn+t)\equiv 0\pmod{M}$ for $0\le n \le N$.
			\item If $c(mn+t)\equiv 0\pmod{M}$ for all $n$, then $a(mn+t)\equiv 0\pmod{M}$ for all $n$.
		\end{enumerate}
	\end{proposition}
	\begin{proposition}[{{\cite[Proposition~2.8]{wom}}}]\label{7kptwist}
		Let $\chi_1$ be a Dirichlet character modulo $M$, and let $\chi_2$ be a primitive Dirichlet character modulo $N$. Let
		\begin{align*}
			f(z)=\sum_{n=0}^{\infty}a(n)q^n\in M_k(M, \chi_1)
		\end{align*}
		and 
		\begin{align*}
			g(z)=\sum_{n=0}^{\infty}a(n)\chi_2(n)q^n.
		\end{align*}
		Then $g(z)\in M_k(MN^2, \chi_1 \chi_2^2)$. In particular, if $f(z)\in M_k(\Gamma_0(M))$ and $\chi_2$ is quadratic, then $g(z)\in M_k(\Gamma_0(MN^2))$.
	\end{proposition}
	\begin{proposition}[{{\cite[Proposition~2.22]{wom}}}]\label{7kpuv}
		Suppose that $f(z)\in M_k(\Gamma_0(N))$ with Fourier expansion
		\begin{align*}
			f(z)=\sum_{n=0}^{\infty}a(n)q^n.
		\end{align*}
		\begin{enumerate}
			\item For any positive integer $t\mid N$, 
			\begin{align*}
				f(z)|U(t):=\sum_{n=0}^{\infty}a(tn)q^n
			\end{align*}
			is the Fourier expansion of a modular form in $M_k(\Gamma_0(N))$.
			\item For any positive integer $t$,
			\begin{align*}
				f(z)\mid V(t):=\sum_{n=0}^{\infty}a(n)q^{tn}
			\end{align*}
			is the Fourier expansion of a modular form in $M_k(\Gamma_0(tN))$.
		\end{enumerate}
		
	\end{proposition}\label{7kprt}
	\begin{proposition}[{{\cite[Lemma~2]{ono}}}]
		Let $f(z)=\sum_{n=0}^{\infty}a(n)q^n$ be a modular form in $M_k(\Gamma_0(N))$ and let $d:=\gcd(r,t)$. If $0\le r < t$, then
		\begin{align*}
			f_{r,t}(z)=\sum_{n\equiv r \pmod{t}}^{} a(n)q^n
		\end{align*}
		is the Fourier expansion of a modular form in $M_k\left(\Gamma_1\left(\frac{Nt^2}{d}\right)\right)$.
	\end{proposition}
	\section{Proof of Main Results}\label{7ks3}
	We now transition to proving our main Theorems \ref{7kt1}--\ref{7kt3}. To prove Theorem \ref{7kt1}, we focus on constructing a holomorphic modular form whose Fourier coefficients are related to $b_3(n)$. 
	
	Using \eqref{7k2.2}, we define
	\begin{align*}
		f_1(z)&:=\dfrac{\eta^{23}(45z)\eta^{3}(90z)\eta^7(z)}{\eta^3(2z)\eta^2(5z)}\\
		&=q^{54}\sum_{n=0}^{\infty}b_3(n)q^n\prod_{n=1}^{\infty}(1-q^{45n})^{23}(1-q^{90n})^3 \left(\prod_{n=1}^{\infty}\dfrac{(1-q^n)^5}{(1-q^{5n})}\right)^2\\
		&\equiv q^{54}\sum_{n=0}^{\infty}b_3(n)q^n\prod_{n=1}^{\infty}(1-q^{45n})^{23}(1-q^{90n})^3\pmod{5}\\
		&:=\sum_{n\ge54}^{\infty}a_1(n)q^n.
	\end{align*}
	We use Theorem \ref{t2.1} to verify that $f_1(z)\in M_{14}(\Gamma_0(540), Id)$, where $Id$ is the trivial Dirichlet character modulo $540$. It follows from Proposition \ref{7kplov} that to prove the congruence $b_3(45n+21,36)\equiv 0\pmod{5}$ it is enough to prove 
	\begin{align*}
		a_1(n)\equiv 0\pmod{5} \text{\quad if \quad} n\equiv 0,30\pmod{45}.
	\end{align*}
	We next consider Proposition \ref{7kptwist} to construct a modular form $g_1(z)\in M_{14}(\Gamma_0(4860), Id)$ as 
	\begin{align*}
		g_1(z):=\sum_{n\ge 54}^{\infty}\left(\dfrac{n}{3}\right)a_1(n)q^n.
	\end{align*}
	Also, we define another modular form $F_1(z)\in M_{14}(\Gamma_0(4860), Id)$ by
	\begin{align*}
		F_1(z):=f_1(z)-g_1(z)=\sum_{(n/3)=-1}^{}2a_1(n)q^n+\sum_{n\equiv 0\pmod{3}}^{}a_1(n)q^n:=\sum_{n\ge 54}^{\infty}c_1(n)q^n.
	\end{align*}
	Thus, it follows by Proposition \ref{7kpuv} that the modular form
	\begin{align*}
		F_1(z)\mid U(15)=\sum_{n=0}^{\infty}c_1(15n)q^n
	\end{align*}
	is also in $M_{14}(\Gamma_0(4860), Id)$. It follows from Sturm's criteria Theorem \ref{sturm} that if $c_1(15n)\equiv 0\pmod{5}$ when $n\le 13609$, then $c_1(15n)\equiv 0\pmod{5}$ for all $n$, which is precisely $a_1(45n+0,30)\equiv 0\pmod{5}$ for all $n$. By Proposition \ref{7kplov} (2), this will imply that $b_3(45n+36,21)\equiv 0\pmod{5}$ for all $n$. Using \textit{Mathematica}, we verify that $b_3(45n+36,21)\equiv 0\pmod{5}$ up to $n\le 1513$. Therefore, by Proposition \ref{7kplov} (1), $a_1(45n+0,30)\equiv 0\pmod{5}$ for $n\le 1513$ which proves Theorem \ref{7kt1}.\\
	
	We now proceed to prove Theorem \ref{7kt2}. Again using \eqref{7k2.2}, we define
	\begin{align*}
		f_2(z)&:=\dfrac{\eta^{37}(55z)\eta(110z)\eta^{7}(z)}{\eta^3(2z)\eta^2(5z)}\\
		&\equiv q^{89}\sum_{n=0}^{\infty}b_3(n)q^n\prod_{n=1}^{\infty}(1-q^{55n})^{37}(1-q^{110n}) \pmod{5}\\
		&:=\sum_{n\ge 89}^{\infty}a_2(n)q^n.
	\end{align*}
	By Theorem \ref{t2.1}, it is easy to verify that $f_2(z)\in M_{20}(\Gamma_0(220), Id)$ where $Id$ is the trivial Dirichlet characater modulo $220$. Using Proposition \ref{7kpuv}, we verify that 
	\begin{align*}
		f_2(z)|U(55)=\sum_{n=0}^{\infty}a_2(55n)q^n
	\end{align*}
	is also in $M_{20}(\Gamma_0(220), Id)$. By Proposition \ref{7kprt}, we define $f_{1,11}(z)\in M_{20}(\Gamma_1(26620))$ as
	\begin{align*}
		f_{1,11}(z)=\sum_{n\equiv 1\pmod{11}}^{}a_2(55n)q^n.
	\end{align*}
	Now, we define another modular form $F_2(z)\in M_{20}(\Gamma_1(26620), Id)$ by
	\begin{align*}
		F_2(z)&:=f_2(z)|U(55)-f_{1,11}(z)\\
		&=\sum_{n\not \equiv 1\pmod{11}}^{}a_2(55n)q^n.
	\end{align*}
	It follows from Theorem \ref{sturm} that if $a_2(55n)\equiv 0\pmod{5}$ when $n\le 87121$ and $n\not \equiv 1\pmod{11}$, then $a_2(55n)\equiv 0\pmod{5}$ when $n\not \equiv 1\pmod{11}$, for all $n$. By Proposition \ref{7kplov} (2), this will imply that $b_3(55n+21)\equiv 0\pmod{5}$ when $n\not \equiv 1\pmod{11}$, for all $n$. Using \textit{Mathematica}, we verify that $b_3(55n+21)\equiv 0\pmod{5}$ when $n\le 721$ and $n\not \equiv 1\pmod{11}$. Therefore, by Proposition \ref{7kplov} (1), $a_2(55n)\equiv 0\pmod{5}$ when $n\not \equiv 1\pmod{11}$ for $n\le 721$ which completes the proof \eqref{7ke1}.
	
	To prove \eqref{7ke2}, we define
	\begin{align*}
		f_3(z)&:=\dfrac{\eta^{25}(35z)\eta(70z)\eta^{11}(z)}{\eta^3(2z)\eta^2(7z)}\\
		&\equiv q^{39}\sum_{n=0}^{\infty}b_3(n)q^n\prod_{n=1}^{\infty}(1-q^{35n})^{25}(1-q^{70n}) \pmod{7}\\
		&:=\sum_{n\ge 39}^{\infty}a_3(n)q^n.
	\end{align*}
	By Theorem \ref{t2.1}, it is easy to verify that $f_3(z)\in M_{16}(\Gamma_0(70), Id)$ where $Id$ is the trivial Dirichlet characater modulo $70$. \\
	Using Proposition \ref{7kpuv}, we find that 
	\begin{align*}
		f_3(z)|U(35)=\sum_{n=0}^{\infty}a_3(35n)q^n
	\end{align*}
	is also in $M_{16}(\Gamma_0(70), Id)$. By Proposition \ref{7kprt}, we define $f_{1,5}(z)\in M_{14}(\Gamma_1(1750))$ as
	\begin{align*}
		f_{1,5}(z)=\sum_{n\equiv 1\pmod{5}}^{}a_3(35n)q^n.
	\end{align*}
	Now, we define another modular form $F_3(z)\in M_{14}(\Gamma_1(1750), Id)$ by
	\begin{align*}
		F_3(z)&:=f_3(z)|U(35)-f_{1,5}(z)\\
		&=\sum_{n\not \equiv 1\pmod{5}}^{}a_3(35n)q^n.
	\end{align*}
	It follows from Theorem \ref{sturm} that if $a_3(35n)\equiv 0\pmod{7}$ when $n\le 4801$ and $n\not \equiv 1\pmod{5}$, then $a_3(175n+0, 70,105,140)\equiv 0\pmod{7}$ for all $n$. By Proposition \ref{7kplov} (2), this will imply that $b_3(175n+31,101,136,171)\equiv 0\pmod{7}$ for all $n$. Using \textit{Mathematica}, we verify that $b_3(35n+31)\equiv 0\pmod{7}$ when $n\le 193$ and $n\not \equiv 1\pmod{5}$. Therefore, by Proposition \ref{7kplov} (1), $a_3(175n+0, 70,105,140)\equiv 0\pmod{7}$ for $n\le 193$ which completes the proof of Theorem \ref{7kt2}.\\
	
	Now, to prove Theorem \ref{7kt4}, we define
	\begin{align*}
		f_4(z)&:=\dfrac{\eta^{31}(49z)\eta(98z)\eta^{11}(z)}{\eta^3(2z)\eta^2(7z)}\\
		&\equiv q^{67}\sum_{n=0}^{\infty}b_3(n)q^n\prod_{n=1}^{\infty}(1-q^{49n})^{31}(1-q^{98n}) \pmod{7}\\
		&:=\sum_{n\ge 67}^{\infty}a_4(n)q^n.
	\end{align*}
	By Theorem \ref{t2.1}, $f_4(z)\in M_{19}(\Gamma_0(392), Id)$. Further, to prove $b_3(49n+31)\equiv 0\pmod{7}$, it is enough to show that $a_4(49n)\equiv 0\pmod{7}$. With the help of Proposition \ref{7kpuv}, we confirm that 
	\begin{align*}
		f_4(z)|U(49)=\sum_{n=0}^{\infty}a_4(49n)q^n
	\end{align*}
	is also in $M_{19}(\Gamma_0(392), Id)$. From Proposition \ref{7kplov} (2), if $a_4(49)\equiv 0\pmod{7}$ for all $n$, then $b_3(49n+31)\equiv 0\pmod{7}$ for all $n$.  Using \textit{Mathematica}, we verify that $b_3(49n+31)\equiv 0\pmod{7}$ when $n\le 1065$. This implies from Proposition \ref{7kplov} (1) that $a_4(49n)\equiv 0\pmod{7}$ for $n\le 1065$.	Therefore, from Theorem \ref{sturm}, if $a_4(49n)\equiv 0\pmod{7}$ when $n\le 1065$, then $a_4(49)\equiv 0\pmod{7}$ for all $n$. This completes the proof of Theorem \ref{7kt4}.\\
	
	Lastly to prove Theorem \ref{7kt3}, we define
	\begin{align*}
		f_5(z)&:=\dfrac{\eta^{13}(63z)\eta^{5}(126z)\eta^{11}(z)}{\eta^3(2z)\eta^2(7z)}\\
		&\equiv q^{60}\sum_{n=0}^{\infty}b_3(n)q^n\prod_{n=1}^{\infty}(1-q^{63n})^{13}(1-q^{126n})^5\pmod{7}\\
		&:=\sum_{n\ge60}^{\infty}a_5(n)q^n.
	\end{align*}
	By Theorem \ref{t2.1}, it is verified that $f_5(z)\in M_{12}(\Gamma_0(378), Id)$. By Proposition \ref{7kplov}, to prove the congruence for $b_3(n)$ it suffices to prove that 
	\begin{align*}
		a_5(n)\equiv 0\pmod{7} \text{\quad if \quad} n\equiv 27, 45, 54\pmod{63}.
	\end{align*}
	Using Proposition \ref{7kptwist}, we construct a modular form $g_5(z)\in M_{12}(\Gamma_0(18522), Id)$ as 
	\begin{align*}
		g_5(z):=\sum_{n\ge 60}^{\infty}\left(\dfrac{n}{7}\right)a_5(n)q^n.
	\end{align*}
	Now, we define another modular form $F_5(z) \in M_{12}(\Gamma_0(18522), Id)$ by
	\begin{align*}
		F_5(z):=f_5(z)-g_5(z)=\sum_{(n/7)=-1}^{}2a_5(n)q^n+\sum_{n\equiv 0\pmod{7}}^{}a_5(n)q^n.
	\end{align*}
	By Proposition \ref{7kpuv}, we see that
	\begin{align*}
		&F_5(z)|U(9)-f_5(z)|U(63)|V(7)\\
		&= \sum_{(n/7)=-1}^{}2a_5(9n)q^n+\sum_{n\equiv 0\pmod{7}}^{}a_5(9n)q^n -\sum_{}^{}a_5(63n)q^{7n}\\
		&=\sum_{(n/7)=-1}^{}2a_5(9n)q^n
	\end{align*}
	is in $M_{12}(\Gamma_0(129654), Id)$.
	It follows from Theorem \ref{sturm} that if $a_5(9n)\equiv 0\pmod{7}$ when $n\le 296353$ and $(n/7)=-1$ then $a_5(63n+27,45,54)\equiv 0\pmod{7}$ for all $n$. By Proposition \ref{7kplov} (2), this will imply that $b_3(63n+30,48,57)\equiv 0\pmod{7}$ for all $n$. Using \textit{Mathematica}, we verify that $b_3(63n+30,48,57)\equiv 0\pmod{7}$ when $n\le 865$. Therefore, by Proposition \ref{7kplov} (1), $a_5(63n+27,45,54)\equiv 0\pmod{7}$ for $n\le 865$, which completes the proof of Theorem \ref{7kt3}.

	\section{Concluding Remarks}\label{7ks5}
	A partition $k$-tuple $(\pi_1, \pi_2,\dots, \pi_k)$ of weight $n$ is a $k$-tuple of partitions $\pi_1, \pi_2,\dots, \pi_k$ such that their sum equals $n$. The definition of cubic partition pairs and triples can be extended for partition $k$-tuples with multicolored even and odd parts. We let $a^k_{r,s}(n)$ denote the colored partition $k$-tuples with $r$-colored even parts and $s$-colored odd parts. The generating function for $a^k_{r,s}(n)$ is given by
	\begin{align*}	\sum_{n=0}^{\infty}a_{r,s}^k(n)q^n=\dfrac{f_2^{(s-r)k}}{f_1^{sk}}.
	\end{align*}
	The partition function $a_{r,s}^k(n)$ can also be interpreted as the partition with $rk$ and $sk$ colored even and odd parts, respectively, studied by Sellers and the authors in \cite{tsf}. Based on computational evidence we note that the partition function $a_{r,s}^k(n)$ has several congruences with similar arithmetic progressions as proved in this paper. For example,
	\begin{align*}
		a_{2,3}^3(63n+29)&\equiv a_{2,3}^3(63n+50)\equiv 0\pmod{7}\\
		a_{2,3}^5(77n+74)&\equiv 0\pmod{11} \text{\quad if \quad} n\not \equiv 4\pmod{7}.
	\end{align*}
	These and various other congruences can be similarly proved using the Sturm's criterion.


\bigskip
\bigskip

\noindent
Department of Mathematics\\
Ramanujan School of Mathematical Sciences\\
Pondicherry University\\
Puducherry- 605 014, India.\\

\noindent Email: \texttt{tthejithamp@pondiuni.ac.in}

\noindent	Email: \texttt{dr.fathima.sn@pondiuni.ac.in} (\Letter)
\end{document}